\documentclass[12pt,a4paper]{article}
\usepackage[margin=0.75in]{geometry}
\usepackage[T1]{fontenc}
\usepackage{lmodern}
\usepackage{amsmath,amssymb,amsthm,microtype}
\usepackage[labelsep=period]{caption}
\usepackage{xcolor}
\usepackage{tikz}
\allowdisplaybreaks[2]
\newtheorem{theorem}{Theorem}[section]
\newtheorem{lemma}[theorem]{Lemma}
\newtheorem{proposition}[theorem]{Proposition}

\newtheorem{claim}[theorem]{Claim}
\newtheorem{fact}[theorem]{Fact}
\newtheorem{conjecture}{Conjecture}

\numberwithin{equation}{section}
\theoremstyle{definition}

\newcommand{\odd}{\chi'_o}
\newcommand{\bd}{\partial}
\newcommand{\sd}{\mathbin{\Delta}}

\title{\fontsize{15.5}{19}\selectfont Odd edge colorings under connectivity and degree conditions}
\author{Boram Park\thanks{Department of Mathematics Education, Seoul National University, Seoul 08826, Republic of Korea.
\mbox{E-mail: \texttt{borampark@snu.ac.kr}}}}
\date{\today}

\begin{document}
\maketitle

\begin{abstract}
\normalsize
The odd chromatic index $\odd(G)$ of a graph $G$ is the minimum number of colors in an edge coloring of $G$ in which each color used at a vertex occurs  an odd number of times.
Kano, Maezawa, and Ozeki conjectured that $\odd(G)\le3$ for every $3$-connected graph $G$ of odd order with minimum degree at least $4$.
Yokoi conjectured that the same conclusion holds for $2$-connected graphs of odd order with sufficiently large minimum degree.

We prove a strengthening of the first conjecture by showing that a $3$-connected graph $G$ satisfies $\odd(G)=4$ if and only if $G$ has a vertex $w$ of degree $4$, every other vertex has degree $3$, and $G-w$ is bipartite.
We disprove the second conjecture by constructing $2$-connected graphs of odd chromatic index $4$ with arbitrarily large edge connectivity.
For each integer $k\ge4$, we also determine the minimum order of a $2$-connected graph with minimum degree at least $k$ and odd chromatic index $4$, and prove uniqueness up to isomorphism.
\end{abstract}


\medskip


\section{Introduction}\label{sec:intro}

All graphs are finite and simple unless otherwise specified.
For a vertex $v$ of a graph $G$, let $\deg_G(v)$ and $N_G(v)$ denote its degree and neighborhood, respectively.
We write $V_e(G)$ for the set of vertices of even degree in $G$ and $V_o(G)$ for the set of vertices of odd degree in $G$.
If $V_o(G)\ne\emptyset$, then let $\delta_o(G)=\min\{\deg_G(v)\mid v\in V_o(G)\}$ be the smallest odd degree in $G$.
A graph $G$ is \emph{odd} if every vertex has odd degree, that is, $V_e(G)=\emptyset$.

An \emph{odd edge coloring} of a graph $G$ is an edge coloring in which each nonempty color class induces an odd subgraph.
Equivalently, for each vertex $v$ of $G$ and each color $c$, the number of edges of color $c$ incident with $v$ is zero or odd.
For a positive integer $k$, an \emph{odd $k$-edge-coloring} of $G$ is an odd edge coloring with at most $k$ colors.
The \emph{odd chromatic index} $\odd(G)$ of a graph $G$ is the minimum number of colors in an odd edge coloring of $G$.

An odd edge coloring of $G$ corresponds to a decomposition of $G$ into edge-disjoint odd subgraphs.
Such decompositions are a natural counterpart to decompositions into even subgraphs, which play an important role in graph theory.
We refer to the survey of Petru\v{s}evski and
\v{S}krekovski~\cite{PS21} for background on odd edge colorings.

In 1992, Pyber~\cite{Pyber} showed the following.

\begin{theorem}[{\cite{Pyber}}, see also {\cite{LPY}}]\label{thm:pyber}
Let $G$ be a graph.
Then $\odd(G)\le4$.
Moreover, if $G$ is connected and has even order, then $\odd(G)\le3$.
\end{theorem}

A connected graph of odd chromatic index $4$ must have odd order by Theorem~\ref{thm:pyber} and must be bridgeless by a result of Petru\v{s}evski~\cite{P18}.
M\'atrai~\cite{Matrai} 
constructed infinitely many
connected graphs of odd chromatic index $4$, and every graph in his construction has a cut vertex.
A result of Atanasov, Petru\v{s}evski, and \v{S}krekovski~\cite{APS} yields infinitely many $2$-connected graphs of odd chromatic index $4$.
In view of these results, we ask how highly connected a graph of odd chromatic index $4$ can be.
Kano, Maezawa, and Ozeki~\cite{KMO} constructed infinitely many $3$-connected graphs of odd chromatic index $4$.
They also obtained the following two sufficient conditions for $\odd(G)\le3$.

\begin{theorem}[{\cite{KMO}}]\label{thm:kmo}
Let $G$ be a $3$-connected graph of odd order.
If $G$ has at least two vertices of even degree or is $4$-connected, then $\odd(G)\le3$.
\end{theorem}

By Theorems~\ref{thm:pyber} and~\ref{thm:kmo}, the largest possible connectivity of a graph of odd chromatic index $4$ is $3$.
Every $3$-connected graph of odd chromatic index $4$ has odd order, so by Theorem~\ref{thm:kmo} and the handshaking lemma we conclude that exactly one vertex has even degree.
Kano, Maezawa, and Ozeki asked whether a vertex of degree $3$ must also exist.

\begin{conjecture}[{\cite{KMO}}]\label{conj:kmo}
Let $G$ be a $3$-connected graph of odd order.
If $G$ has minimum degree at least $4$, then $\odd(G)\le3$.
\end{conjecture}

Kano, Maezawa, and Ozeki~\cite{KMO} showed that a sufficient condition used in the $4$-connected case can fail under the hypotheses of Conjecture~\ref{conj:kmo}.
Their construction of $3$-connected graphs of odd chromatic index $4$ relies on the following result.

\begin{theorem}[{\cite{KMO}}]\label{thm:kmo-four}
Let $G$ be a connected graph with a vertex $w$ of degree $4$ such that every other vertex has degree $3$.
If $G-w$ is bipartite and $w$ has exactly two neighbors in each partite set of $G-w$, then $\odd(G)=4$.
\end{theorem}

We show that the conditions in Theorem~\ref{thm:kmo-four} are also necessary for $3$-connected graphs, thereby proving Conjecture~\ref{conj:kmo}.

\begin{theorem}\label{thm:three}
Let $G$ be a $3$-connected graph.
Then $\odd(G)=4$ if and only if there is a vertex $w$ such that $G-w$ is bipartite, $\deg_G(w)=4$, and $\deg_G(v)=3$ for every $v\in V(G)\setminus\{w\}$.
In this case, $w$ has exactly two neighbors in each partite set of $G-w$.
\end{theorem}

Since $\odd(G)\le4$ for every graph $G$ by Theorem~\ref{thm:pyber}, Theorem~\ref{thm:three} characterizes the $3$-connected graphs that admit an odd $3$-edge-coloring, and the condition can be tested in linear time.
This answers in the affirmative, for $3$-connected simple graphs, the question of Petru\v{s}evski and \v{S}krekovski~\cite{PS21} of whether one can decide in polynomial time if a given graph admits an odd $3$-edge-coloring, as well as its restrictions to graphs with bounded even degrees~\cite{PS}.

By Theorem~\ref{thm:three}, every $3$-connected graph of odd chromatic index $4$ has minimum degree $3$.
Therefore, it is natural to ask whether the minimum degree is still bounded if we assume only $2$-connectivity.
Kano, Maezawa, and Ozeki attribute the following conjecture to Yokoi.

\begin{conjecture}[{\cite{KMO}}]\label{conj:yokoi}
There exists a constant $d_0$ such that every $2$-connected graph $G$ of odd order and minimum degree at least $d_0$ satisfies $\odd(G)\le3$.
\end{conjecture}

We disprove Conjecture~\ref{conj:yokoi}.

\begin{theorem}\label{thm:yokoi}
There exist $2$-connected graphs of odd chromatic index $4$ with arbitrarily large edge connectivity.
\end{theorem}

Theorem~\ref{thm:yokoi} shows that the minimum degree of a $2$-connected graph of odd chromatic index $4$ can be arbitrarily large.
We may ask whether this remains true if the graph has exactly one vertex of even degree.

\begin{theorem}\label{thm:unique-even}
Let $G$ be a $2$-connected graph with $\odd(G)=4$.
If $G$ has exactly one vertex of even degree, then $\delta_o(G)=3$.
\end{theorem}

As noted above, every $3$-connected graph of odd chromatic index $4$ has exactly one vertex of even degree.
Thus Theorem~\ref{thm:unique-even} extends Conjecture~\ref{conj:kmo} to $2$-connected graphs with exactly one vertex of even degree. 
When this vertex has degree $2$, the graphs satisfying the hypotheses of Theorem~\ref{thm:unique-even} are characterized in~\cite{PS}.

For a given integer $k\ge4$, we now ask for the minimum order of a $2$-connected graph $G$ with $\delta(G)\ge k$ and $\odd(G)=4$.
To describe the unique graph attaining this minimum, we introduce the following construction.
For a loopless multigraph $M$ and a positive integer $m$, let $Q(M,m)$ be the graph obtained from $M$ by replacing each edge $xy$ with a new copy of $K_{2m+2}-e$, identifying $x$ and $y$ with the endpoints of the missing edge.
Let $C_r$ denote the cycle of length $r$.

\begin{theorem}\label{thm:minimum}
Let $k\ge4$ be an integer and let $s$ be the least odd integer with $s\ge k$.
Among all $2$-connected graphs $G$ with $\delta(G)\ge k$ and $\odd(G)=4$, the minimum order is $3s$.
The unique graph attaining this minimum, up to isomorphism, is $Q(C_3,(s-1)/2)$.
\end{theorem}

The paper is organized as follows.
In Section~\ref{sec:partition}, we use connected bipartitions to study the structure of $2$-connected graphs of odd chromatic index~$4$.
Section~\ref{sec:fragments} contains two lemmas on $S$-joins and minimal fragments.
In Section~\ref{sec:one}, we prove Theorem~\ref{thm:three}.
In Section~\ref{sec:two}, we prove Theorems~\ref{thm:yokoi}, \ref{thm:unique-even}, and~\ref{thm:minimum}.

\section{Parity and connectivity}\label{sec:partition}

Let $G$ be a graph.
For $A\subseteq V(G)$, let $N_G(A)$ be the set of vertices outside $A$ with a neighbor in $A$.
For disjoint vertex sets $A$ and $B$, let $e_G(A,B)$ be the number of edges joining $A$ and $B$.
Let $F\subseteq E(G)$.
For $v\in V(G)$, let $\deg_F(v)$ be the number of edges of $F$ incident with $v$.
We write
\[
 V(F)=\{v\in V(G)\mid \deg_F(v)>0\}
 \quad\text{and}\quad \bd F=\{v\in V(G)\mid \deg_F(v)\text{ is odd}\}.
\]
We often identify $F$ with the graph $(V(F),F)$, which has no isolated vertices.
Thus the order of $F$ means $|V(F)|$.
The graph $G-F$ has vertex set $V(G)$ and edge set $E(G)\setminus F$.

For $S\subseteq V(G)$, an \emph{$S$-join} of $G$ is an edge set $F\subseteq E(G)$ with $\bd F=S$.
In particular, the empty edge set is an $\emptyset$-join.
An \emph{odd factor} of $G$ is a spanning subgraph in which every vertex has odd degree.
For sets $A$ and $B$, let $A\sd B$ denote their symmetric difference.

We collect some known results that will be used in our proofs.

\begin{theorem}\label{thm:coloring}
Let $G$ be a graph.
In  \textup{(ii)}, assume that $G$ has no isolated vertices.
\begin{enumerate}
\item[\textup{(i)}] \textup{(M\'atrai~\cite{Matrai}, see also \cite{PS})}
Let $v\in V(G)$ and suppose that $G-v$ is a forest.
Then we can color $E(G)$ with two colors so that the odd edge coloring condition holds at every vertex other than $v$.
\item[\textup{(ii)}] \textup{(Kano, Katona, and Varga~\cite{KKV})}
We have $\odd(G)\le2$ if and only if the components of $G[V_o(G)]$ can be partitioned into two (possibly empty) classes with vertex sets $A$ and $B$ such that for every component $C$ of $G[V_e(G)]$,
\[
 e_G(A,V(C))\equiv e_G(B,V(C))\equiv |V(C)|\pmod 2.
\]
In particular, if every component of $G[V_e(G)]$ has even order, then $\odd(G)\le2$.
\item[\textup{(iii)}] \textup{(Edmonds and Johnson~\cite{EJ}, see also \cite{KKV})}
Let $S\subseteq V(G)$.
Then $G$ has an $S$-join if and only if every component of $G$ contains an even number of vertices of $S$.
In particular, if $G$ is connected and $|S|$ is even, then every spanning tree of $G$ contains an $S$-join.
\end{enumerate}
\end{theorem}

The argument for Fact~\ref{fact:join}\textup{(ii)} is due to
Kano, Maezawa, and Ozeki~\cite[proof of Theorem~5]{KMO}.

\begin{fact}\label{fact:join}
Let $G$ be a graph.
\begin{enumerate}
\item[\textup{(i)}] For every $w\in V(G)$ and every $F\subseteq E(G)$, we have
\[
 V_e(G-w)=(V_e(G)\setminus\{w\})\sd N_G(w)
 \quad\text{and}\quad
 V_e(G-F)=V_e(G)\sd\bd F.
\]
In particular, if $F$ is a $V_e(G)$-join, then $G-F$ is an odd factor of $G$.
\item[\textup{(ii)}] Suppose that $G$ has a unique vertex $w$ of even degree and let $S=N_G(w)$.
If $G-w$ has an $S$-join $F$ such that $|V(F)|$ is odd and every component of $F$ meets $S$, then $\odd(G)\le3$.
\end{enumerate}
\end{fact}

\begin{proof}
\textup{(i)} The degree of a remaining vertex changes parity precisely when it loses an odd number of incident edges.
This occurs at the vertices of $N_G(w)$ when we delete $w$ and at the vertices of $\bd F$ when we delete $F$.
If $\bd F=V_e(G)$, then $V_e(G-F)=\emptyset$.

\smallskip
\noindent\textup{(ii)} Let $H=G-w$.
By part~\textup{(i)}, we have $V_e(H)=N_G(w)=S$, so $H-F$ is an odd factor of $H$.
Let $R$ be obtained from $F$ by adding $w$ and joining $w$ to every vertex of $S$.
The graph $R$ is connected since every component of $F$ meets $S$, and its order $|V(F)|+1$ is even.
Moreover, $\bd F=S$ and $|S|$ is even, so every vertex of $R$ has even degree.
By Theorem~\ref{thm:coloring}\textup{(iii)}, $R$ has a $V(R)$-join $F'$.
Then $F'$ is an odd factor of $R$, and so is $R-F'$ by part~\textup{(i)}.
Thus coloring  $E(H-F)$, $F'$, and $E(R-F')$ by color $1$, $2$, and $3$, respectively, gives the desired coloring.
\end{proof}

A \emph{connected bipartition} of $G$ is a bipartition $(X,Y)$ of $V(G)$ such that both $G[X]$ and $G[Y]$ are connected.
The case $|X|=1$ of the following lemma is due to M\'atrai~\cite{Matrai} and also follows from a result of Petru\v{s}evski~\cite{P18}.

\begin{lemma}\label{lem:split}
Let $G$ be a connected graph of odd order and let $w$ be a vertex of even degree in $G$.
Suppose that $G-w$ has a connected bipartition $(X,Y)$ in which $|X\cap V_e(G)|$ and $|X\cap N_G(w)|$ are odd.
Then $\odd(G)\le3$.
\end{lemma}

\begin{proof}
Let $H=G-w$ and $S=V_e(H)$.
By Fact~\ref{fact:join}\textup{(i)}, $S=(V_e(G)\setminus\{w\})\sd N_G(w)$.
Then, since $w\notin X$, 
$ |X\cap S|\equiv |X\cap V_e(G)|+|X\cap N_G(w)| \pmod 2$. 
By the two parity conditions, $
 |X\cap S|\equiv  0\pmod 2$.
Since $|S|\equiv |V(H)|\equiv0\pmod 2$,   $|Y\cap S|$ is also even.
For each $Z\in\{X,Y\}$, choose a $(Z\cap S)$-join $F_Z$ in a spanning tree of $H[Z]$ by Theorem~\ref{thm:coloring}\textup{(iii)}.
Let $F=F_X\cup F_Y$.
Since $\bd F=\bd F_X\cup\bd F_Y=S=V_e(H)$, $H-F$ is an odd factor of $H$ by Fact~\ref{fact:join}\textup{(i)}.
Give all edges of $H-F$ color $3$.

No uncolored edge joins $X$ and $Y$.
For $Z\in\{X,Y\}$, let $R_Z$ consist of the uncolored edges with an endpoint in $Z$.
Since $|X\cap N_G(w)|$ is odd and $\deg_G(w)$ is even, $|Y\cap N_G(w)|=\deg_G(w)-|X\cap N_G(w)|$ is also odd.
Thus $\deg_{R_Z}(w)=|Z\cap N_G(w)|$ is odd for both choices of $Z$.
Since $E(R_Z-w)=F_Z$ and $F_Z$ lies in a tree, $R_Z-w$ is a forest.
By Theorem~\ref{thm:coloring}\textup{(i)}, we can color each $R_Z$ with colors $1$ and $2$ so that the odd edge coloring condition holds at every vertex other than $w$.
As $\deg_{R_Z}(w)$ is odd, the two color counts at $w$ in $R_Z$ have opposite parities.
By interchanging colors $1$ and $2$ in each $R_Z$ if necessary, we may assume that the two counts at $w$ have parities $(1,0)$ in $R_X$ and $(0,1)$ in $R_Y$.
Thus both counts at $w$ are odd in $G$. At every other vertex, the incident edges of colors $1$ and $2$ all lie in a single $R_Z$.
Therefore $\odd(G)\le3$.
\end{proof}

Petru\v{s}evski~\cite{P18} and Liu, Petru\v{s}evski, and Yang~\cite{LPY} studied the end blocks of $G-w$ for a chosen vertex $w$ of even degree in their respective minimal counterexamples.
We use a similar assertion for \emph{every} $w\in V_e(G)$.

If a block $B$ of a connected graph $H$ contains exactly one cut vertex $z$ of $H$, then we call $B$ an \emph{end block} and $V(B)\setminus\{z\}$ the \emph{interior} of $B$.
Suppose that $G$ is $2$-connected, $H=G-w$, and $A$ is the interior of an end block of $H$ with cut vertex $z$.
Then $N_H(A)=\{z\}$.
Since $G-z$ is connected, $w$ has a neighbor in $A$, so $N_G(A)=\{w,z\}$.

\begin{lemma}\label{lem:blocks}
Let $G$ be a $2$-connected graph of odd order with $\odd(G)=4$ and at least two vertices of even degree.
Then for every $w\in V_e(G)$, the graph $G-w$ has a cut vertex and every vertex in the interior of each end block of $G-w$ has odd degree in $G$.
\end{lemma}

\begin{proof}
Suppose that the conclusion fails for some $w\in V_e(G)$.
Let $H=G-w$.
Since $G$ is $2$-connected, $H$ is connected. As $G$ has odd order and $|E(G)|\ge\odd(G)=4$, we have $|V(G)|\ge5$ and hence $|V(H)|\ge4$. Thus $H$ is $2$-connected or has a cut vertex.
By the handshaking lemma, $|V_e(G)|$ is odd and hence $|V_e(G)|\ge3$.
Therefore $|V(H)\cap V_e(G)|\ge2$.
By $2$-connectivity, $|N_G(w)|\ge2$.

Choose a set $X\subsetneq V(H)$ of minimum size subject to the following three conditions.

\noindent\textup{(i)} $(X,V(H)\setminus X)$ is a connected bipartition of $H$.\\
\noindent\textup{(ii)} $X\cap V_e(G)\ne\emptyset$ and $X\cap N_G(w)\ne\emptyset$.\\
\noindent\textup{(iii)} $X$ contains no cut vertex of $H$.

If $H$ is $2$-connected, then setting $X=V(H)\setminus\{z\}$ satisfies conditions~\textup{(i)}--\textup{(iii)} for any $z\in V(H)$.
Otherwise, since the conclusion fails for $w$, some end block of $H$ has an interior $A$ meeting $V_e(G)$.
Since $G$ is $2$-connected, $A$ also meets $N_G(w)$, so setting $X=A$ satisfies conditions~\textup{(i)}--\textup{(iii)}. Thus such a set $X$ always exists. 

Let $Y=V(H)\setminus X$.
We show that $|X\cap V_e(G)|=1$ and $|X\cap N_G(w)|=1$.
Suppose to the contrary that 
$|X\cap V_e(G)|\neq1$ or $|X\cap N_G(w)|\neq 1$.
By condition~\textup{(ii)}, both intersections are nonempty, so one of them has size at least two.
The two cases are similar, so we give the details only for the case $|X\cap V_e(G)|\ge2$.
Fix $u\in X\cap N_G(w)$.
We show that we can move a vertex of $X\setminus\{u\}$ to $Y$.
Note that $|X\setminus\{u\}|\ge |X\cap V_e(G)|-1\ge 1$, and so $X\setminus\{u\}\neq \emptyset$.

If $H[X]$ has no cut vertex,  then choose $v\in X\setminus\{u\}$ with a neighbor in $Y$, which is possible by condition~\textup{(iii)}.
Suppose that  $H[X]$ has a cut vertex.
Choose an end block of $H[X]$ whose interior avoids $u$.
Let $z$ be the cut vertex of $H[X]$ in the block.
The only neighbor of the interior in $X$ is $z$.
Since $H-z$ is connected by condition~\textup{(iii)}, some vertex $v$ in the interior has a neighbor in $Y$.
In either case $H[X]-v$ is connected.
Then the set $X\setminus\{v\}$ preserves conditions~\textup{(i)}--\textup{(iii)}, contrary to the minimality of $X$.

In the case $|X\cap N_G(w)|\ge2$, we instead fix $u\in X\cap V_e(G)$ and choose $v$ in the same way.
Then $X\setminus\{v\}$ still contains $u$ and at least one neighbor of $w$, so condition~\textup{(ii)} again holds and we reach the same contradiction.

Finally,  $|X\cap V_e(G)|=1$ and $|X\cap N_G(w)|=1$ and so by Lemma~\ref{lem:split}, we obtain $\odd(G)\le3$, a contradiction.
\end{proof}

Let $B$ be a $2$-connected graph.
A nonempty set $A\subseteq V(B)$ is a \emph{fragment} of $B$ if $|N_B(A)|=2$ and $A\cup N_B(A)\ne V(B)$.
We call a fragment $A$ a \emph{minimal fragment} if no proper subset of $A$ is a fragment of $B$.

\begin{lemma}\label{lem:ends}
Let $B$ be a $2$-connected graph with a $2$-cut.
Let $A$ be a minimal fragment of $B$ and let $N_B(A)=\{x,y\}$. Let $J$ be obtained from $B[A\cup\{x,y\}]$ by adding $xy$ if it is missing.
\begin{enumerate}
\item[\textup{(i)}] \textup{(Berg and Jord\'an~\cite{BJ})}
Every minimal fragment of $B$ induces a connected subgraph, and $B$ has two disjoint minimal fragments with no edge between them.
If $|A|\ge2$, then $J$ is $3$-connected.
\item[\textup{(ii)}] Suppose that $|A|\ge2$.
Then any two distinct vertices of $A\cup\{x,y\}$ are joined by three internally disjoint paths in $B$.
Moreover,  both $B[A\cup\{x\}]$ and $B[A\cup\{y\}]$ are $2$-connected, and 
 $B-a$ is $2$-connected for every $a\in A$.
\end{enumerate}
\end{lemma}
 
\begin{proof}
We prove \textup{(ii)}.
By \textup{(i)}, $J$ is $3$-connected.
By Menger's theorem, any two distinct vertices of $J$ are joined by three internally disjoint paths in $J$.
If one of these paths uses the added edge $xy$, then replace $xy$ by a path from $x$ to $y$ with all internal vertices outside $V(J)$. Such a path exists by $2$-connectivity.
The three paths remain internally disjoint in $B$. Moreover, $3$-connectedness of $J$ also implies that both $J-y=B[A\cup\{x\}]$ and $J-x=B[A\cup\{y\}]$ are $2$-connected.

Let $a\in A$ and suppose that $B-a$ has a cut vertex $b$.
Since $B-b$ is connected, we may choose neighbors $p,q$ of $a$ in distinct components of $B-\{a,b\}$.
Both $p$ and $q$ lie in $V(J)$, so at least one of the three internally disjoint paths between them in $B$ avoids both $a$ and $b$, a contradiction.
Thus $B-a$ is $2$-connected.
\end{proof}

\section{$S$-joins and minimal fragments}\label{sec:fragments}

The two lemmas in this section are used in the proofs of Theorem~\ref{thm:three} and Theorem~\ref{thm:unique-even}.
An $(a,b)$-path is a path whose end vertices are $a$ and $b$.

\begin{lemma}\label{lem:parity}
Let $H$ be a graph, let $S\subseteq V(H)$ have even cardinality, and let $s\in S$ and $u\in V(H)\setminus S$.
If $H-u$ is connected and $H$ contains three internally disjoint $(s,u)$-paths, then $H$ has two $S$-joins whose orders have opposite parities and whose components all meet $S$.
\end{lemma}

\begin{proof}
Let $Q$ be the union of three internally disjoint $(s,u)$-paths $Q_1,Q_2,Q_3$.
Since $H-u$ is connected, we can extend $Q$ to a spanning subgraph $L$ of $H$ by adding one leaf at a time, never at $u$.
Every cycle of $L$ lies in $Q$ and hence contains $s$.

Let $F$ be any $S$-join in $L$.
Each component of $F$ not containing $s$ is a nontrivial tree whose leaves belong to $S$ since $\bd F=S$.
Thus every component of any $S$-join in $L$ meets $S$.
It remains to show that both parities occur.

Note that $L-u$ is connected, $S\subseteq V(L-u)$, and $|S|$ is even. Then $L-u$ contains an $S$-join $F_0$ by Theorem~\ref{thm:coloring}\textup{(iii)}.
For $1\le i<j\le3$, let $F_{ij}=F_0\sd E(Q_i\cup Q_j)$.
Since $Q_i\cup Q_j$ is a cycle, taking the symmetric difference preserves every degree parity, so $\bd F_{ij}=S$.

Let $v\in V(L)\setminus\{s,u\}$.
Since the three paths are internally disjoint, we may label them so that $v\notin V(Q_2\cup Q_3)$.
Since $F_0\sd F_{23}=F_{12}\sd F_{13}=E(Q_2\cup Q_3)$,
the edges incident with $v$ are the same in $F_0$ and $F_{23}$, and likewise in $F_{12}$ and $F_{13}$.
Thus $v$ belongs to an even number of the four joins $F_0,F_{12},F_{13},F_{23}$.
All four joins contain $s$ since $s\in S$, whereas only $F_0$ omits $u$.
Hence
\[
 V(F_0)\sd V(F_{12})\sd V(F_{13})\sd V(F_{23})=\{u\}.
\]
Thus the sum of the orders of the four joins is odd, so both parities occur.
\end{proof}

In proving the following lemma, we adapt an argument of Kano,
Maezawa, and Ozeki~\cite{KMO}
(see Claim~\ref{clm:conditions}).
Related observations on end blocks and cut vertices
appear in~\cite{LPY,P18,PS19}.

\begin{lemma}\label{lem:obstruction}
Let $G$ be a $2$-connected graph with $\odd(G)=4$
and a unique vertex $w$ of even degree.
Let $H=G-w$, $S=N_G(w)$, and $U=V(H)\setminus S$.
Suppose that $w$ has no neighbor of degree $3$. Then there is a
$2$-connected block $B$ of $H$ such that 
\begin{itemize}
    \item $V(B)\cap S \neq \emptyset$, and \item $B$ has
a minimal fragment $A$ with $N_H(A)=N_B(A)$
and $A\cup N_H(A)\subseteq U$.
 \end{itemize}
\end{lemma}

\begin{proof}
Since $V_o(G)=V(H)$ and $w$ has no neighbor of degree $3$, we have
$\delta(H)\ge3$ and $\deg_H(s)\ge4$ for every $s\in S$.

\begin{claim}\label{clm:conditions}
Let $a,b\in S$ be nonadjacent vertices such that $H-\{a,b\}$ is connected.
Then there is a vertex $z\in U\cap(N_H(a)\cup N_H(b))$ that lies on no triangle of $H-\{a,b\}$ whose other two vertices belong to $S$.
\end{claim}

\begin{proof}[Proof of Claim~\ref{clm:conditions}]
For simplicity, let $H_1=H-\{a,b\}$.
Suppose to the contrary that every vertex in $U\cap(N_H(a)\cup N_H(b))$ lies on a triangle of $H_1$ whose other two vertices belong to $S$.
By the handshaking lemma, $H$ and hence $H_1$ have even order.
By Theorem~\ref{thm:coloring}\textup{(iii)}, $H_1$ has a $V(H_1)$-join since $H_1$ is connected.
Let $F_1$ be a $V(H_1)$-join of minimum size.
Let $L=G-F_1$.
Since $\bd F_1=V(H_1)$ and $V_e(G)=\{w\}$, by Fact~\ref{fact:join}\textup{(i)} we have
$V_e(L)=V_e(G)\sd V(H_1)=V(G)\setminus\{a,b\}$, so $V_o(L)=\{a,b\}$.

Let $X$ be the component of $L$ containing $w$.
Since $F_1\subseteq E(H_1)$, we have $N_L(w)=N_G(w) = S \subseteq V(X)$.
Since $V_o(L)=\{a,b\}$, we have $V_o(X)=\{a,b\}$ and
$V_e(X)=V(X)\setminus\{a,b\}$.

We show that $X-\{a,b\}$ is connected.
Suppose to the contrary that $X-\{a,b\}$ has a component $C$
not containing $w$.
Since $X$ is connected, some vertex $z$ of $C$ is adjacent
in $X$ to $a$ or $b$.
Every vertex of $S\setminus\{a,b\}$ is adjacent to $w$ in $X-\{a,b\}$, so $V(C)\cap S=\emptyset$.
Thus $z\in U\cap(N_H(a)\cup N_H(b))$.
By our assumption that the claim is false,
$H_1$ contains a triangle $zxy$ with
$x,y\in S\setminus\{a,b\}$.
If either $zx$ or $zy$ belonged to $L$, then $z$ would lie in
the same component of $X-\{a,b\}$ as $w$, a contradiction to the choice of $z$.
Thus $zx,zy\in F_1$.
Then $F_1\sd\{zx,zy,xy\}$ is a $V(H_1)$-join with fewer edges,
contrary to the minimality of $F_1$. Thus $X-\{a,b\}$ is connected.

Give every edge of $G$ outside $E(X)$ color $3$.
At each vertex of $X$, the edges of color $3$ are precisely
the incident edges of $F_1$, so their number is zero or odd.
Every vertex outside $X$ has odd degree in $G$ and sees only color $3$.
Therefore the edges of color $3$ induce an odd subgraph of $G$.

Since $a$ and $b$ are nonadjacent, $X[V_o(X)]$ consists of
two isolated vertices.
We partition $V_o(X)$ into two (possibly empty) classes $Y_1$ and $Y_2$.
Place $a$ in $Y_1$ and place $b$ in $Y_1$ if $|V_e(X)|$ is even
and in $Y_2$ otherwise.
Then, for $i\in\{1,2\}$, we have
$
 e_X(Y_i,V_e(X))
 =\sum_{v\in Y_i}\deg_X(v)
 \equiv |Y_i|\equiv |V_e(X)|\pmod 2$.
Since $X[V_e(X)]=X-\{a,b\}$ is connected, by
Theorem~\ref{thm:coloring}\textup{(ii)} we obtain an odd edge coloring
of $X$ with colors $1$ and $2$.
Therefore $\odd(G)\le3$, a contradiction.
\end{proof}

Returning to the proof of Lemma~\ref{lem:obstruction},
we first choose a block $B$ of $H$ as follows.
\begin{itemize}
\item If $H$ is $2$-connected, then let $B=H$.
\item If $H$ has a cut vertex, then let $B$ be any end block of $H$.
\end{itemize}
Since $\delta(H)\ge3$, the block $B$ is $2$-connected of order at least $4$.
If $B\ne H$, then $w$ has a neighbor in the interior of $B$ by the $2$-connectivity of $G$.
Thus $V(B)\cap S\neq \emptyset$  in either case.

Now we choose $A\subseteq V(B)$ as follows.
\begin{itemize}
\item If $B$ is $3$-connected, then let $A$ consist of all vertices of $B$ that are not cut vertices of $H$.
\item If $B$ has a $2$-cut, then let $A$ be any minimal fragment of $B$ containing no cut vertex of $H$.
\end{itemize}
In the second case, such a choice is possible by Lemma~\ref{lem:ends}\textup{(i)}. Let $\mathcal{C}$ be the set of all pairs $(B,A)$ obtained in this way.
For every $(B,A)\in\mathcal{C}$, the graph $H[A]$ is connected and
$N_H(A)=N_B(A)$.

In the following, we show that there is a pair $(B,A)\in\mathcal{C}$ such that $A\cup N_H(A)\subseteq U$, and it is sufficient to prove the lemma.
For such a pair, $B$ cannot be $3$-connected, since otherwise $A\cup N_H(A)=V(B)$ would meet $S$. Hence $B$ has a $2$-cut, so $A$ is a minimal fragment of $B$ by construction. Thus such a pair satisfies the conclusion of the lemma.

Suppose to the contrary that $A\cup N_H(A)$ meets $S$ for every $(B,A)\in\mathcal{C}$.
Under this assumption, we prove the following two claims.

\begin{claim}\label{clm:ends}
Let $(B,A)\in \mathcal{C}$.
For every $a\in A$, the graph $B-a$ is $2$-connected.
Moreover, every vertex in $N_H(A)\cap U$ is a cut vertex of $H$ and $A\subseteq S$.
\end{claim}

\begin{proof}[Proof of Claim~\ref{clm:ends}]
Let $a\in A$.
If $B$ is $3$-connected, then $B-a$ is $2$-connected.
Otherwise, $B$ has a $2$-cut and $A$ is a minimal fragment of $B$ by construction.
In this case, $|A|\ge2$ since $|N_H(A)|=2$ and $\delta(H)\ge3$.
Thus $B-a$ is $2$-connected by Lemma~\ref{lem:ends}\textup{(ii)}.

To prove the remaining assertions, we show that every vertex of $U\cap(A\cup N_H(A))$ is a cut vertex of $H$.
Suppose to the contrary that $H-u$ is connected for some $u$ in this set.
By the assumption preceding the claim, $A\cup N_H(A)$ contains a vertex $s\in S$.
If $B$ is $3$-connected, then by Menger's theorem there are three internally disjoint $(s,u)$-paths in $B$.
If $B$ has a $2$-cut, then the three paths exist by Lemma~\ref{lem:ends}\textup{(ii)} since $s,u\in A\cup N_B(A)$.
In either case, since $|S|$ is even and $H-u$ is connected, we obtain by Lemma~\ref{lem:parity} an $S$-join of odd order in $H$ whose components all meet $S$.
By Fact~\ref{fact:join}\textup{(ii)}, we have $\odd(G)\le3$, a contradiction.

Thus every vertex of $N_H(A)\cap U$ is a cut vertex of $H$.
Moreover, $A\cap U=\emptyset$, since $A$ contains no cut vertex of $H$ by the choice of $A$.
Hence $A\subseteq S$.
\end{proof}

\begin{claim}\label{clm:H-cut}
$H$ has a cut vertex.
\end{claim}

\begin{proof}[Proof of Claim~\ref{clm:H-cut}]
Suppose to the contrary that $H$ has no cut vertex.
Since $H$ is connected and $\delta(H)\ge3$, it is $2$-connected. Then $B=H$ for every $(B,A)\in \mathcal{C}$. 
By Claim~\ref{clm:ends}, we have $A\subseteq S$ and $N_H(A)\cap U=\emptyset$ for every $(H,A)\in\mathcal{C}$.

We choose two nonadjacent vertices $a,b$ of $H$ as follows.
\begin{itemize}
\item Suppose that $H$ is $3$-connected. Then $(H,V(H))\in\mathcal{C}$.
By Claim~\ref{clm:ends} and Fact~\ref{fact:join}\textup{(i)}, we have $V(H)=S=V_e(H)$.
Since $|V(H)|=|S|=\deg_G(w)$ is even and every vertex of $H$ has even degree, $H$ is not complete.
Choose any two nonadjacent vertices $a,b$ of $H$.
\item Suppose that $H$ has a $2$-cut. By Lemma~\ref{lem:ends}\textup{(i)} there are two disjoint minimal fragments $A_1,A_2$ of $H$ with no edge between them.
Since $H$ has no cut vertex, both $(H,A_1)$ and $(H,A_2)$ belong to $\mathcal{C}$.
Choose $a\in A_1$ and $b\in A_2$.
\end{itemize}

In either case, $a,b\in S$ and $N_H(a)\cup N_H(b)\subseteq S$.
Moreover, by Claim~\ref{clm:ends}, $H-a$ is $2$-connected,
so $H-\{a,b\}$ is connected.
By Claim~\ref{clm:conditions}, 
$U\cap(N_H(a)\cup N_H(b))\ne\emptyset$, a contradiction.
\end{proof}

By Claim~\ref{clm:H-cut}, we can choose two distinct end blocks $B_1,B_2$ of $H$.
For $i=1,2$, let $z_i$ be the cut vertex of $H$ in $B_i$ and choose $A_i$ so that $(B_i,A_i)\in\mathcal{C}$.
Since $N_H(A_i)=N_{B_i}(A_i)$, it follows from Claim~\ref{clm:ends} that
$A_i\subseteq S$ and $N_H(A_i)\cap U\subseteq\{z_i\}$.
Choose $a_i\in A_i$ nonadjacent to $z_i$ if possible.
Otherwise, choose any $a_i\in A_i$.

The vertices $a_1,a_2$ are nonadjacent since they lie in the interiors of distinct end blocks.
By Claim~\ref{clm:ends}, each $B_i-a_i$ is $2$-connected.
Since each $B_i-a_i$ still contains $z_i$, the graph $H-\{a_1,a_2\}$ is connected.
By Claim~\ref{clm:conditions}, there is a vertex $z\in U$ adjacent to $a_1$ or $a_2$
that lies on no triangle of $H-\{a_1,a_2\}$ whose other two vertices belong to $S$.
Without loss of generality, $z\in U$ is adjacent to $a_1$.

Since $z\in N_H(A_1)\cap U$, we have $z=z_1$.
By the choice of $a_1$, every vertex of $A_1$ is  adjacent to $z$.
Since $A_1\subseteq S$ and $|N_H(A_1)|\le2$, we have
$\delta(H[A_1]-a_1)\ge4-|N_H(A_1)|-1\ge1$.
Hence $H[A_1]-a_1$ contains an edge $xy$.
Since $A_1$ and $A_2$ are disjoint, it holds that $xy\in E(H-\{a_1,a_2\})$.
Thus $zxy$ is a triangle of $H-\{a_1,a_2\}$ with $x,y\in S$, contrary to the choice of $z$.
\end{proof}

\section{The $3$-connected case}\label{sec:one}

\begin{proof}[Proof of Theorem~\ref{thm:three}]
\noindent\emph{Sufficiency.}
Suppose that $\deg_G(w)=4$, that every other vertex has degree $3$, and that $G-w$ is bipartite with partite sets $X$ and $Y$.
Let $p=|X\cap N_G(w)|$ and $q=|Y\cap N_G(w)|$.
Counting the edges of $G-w$ from each side gives $ 3|X|-p=|E(G-w)|=3|Y|-q$.
Thus $p-q$ is a multiple of $3$.
Since $p+q=4$, the difference $p-q$ is even and has absolute value at most $4$.
Hence $p=q=2$.
By Theorem~\ref{thm:kmo-four}, we have $\odd(G)=4$.

\smallskip
\noindent\emph{Necessity.}
Suppose that $\odd(G)=4$.
By Theorems~\ref{thm:pyber} and~\ref{thm:kmo}, $G$ has odd order and  has a unique vertex $w$ of even degree.
Let
\[
 H=G-w,\qquad S=N_G(w),\qquad S_1=\{a\in S\mid \deg_H(a)=2\}.
\]
Since $G$ is $3$-connected and $w$ is its only vertex of even degree, $H$ is $2$-connected, $V_e(H)=S$, and $|S|\ge4$.
Every fragment of $H$ meets $S$, since otherwise its two neighbors would separate it from $w$ in $G$.
If $S_1=\emptyset$, then $w$ has no neighbor of degree $3$ in $G$, which implies from Lemma~\ref{lem:obstruction} that $H$ has a fragment disjoint from $S$, a contradiction. Hence $S_1\ne\emptyset$.

\begin{claim}\label{clm:part} The following hold.
\begin{itemize}
    \item[\textup{(i)}] Let $a\in S_1$.
If $F$ is a connected subgraph of $H$ with $\deg_F(a)=2$ and $V_o(F)\subseteq S$, then $F-a$ has a component of odd order.
\item[\textup{(ii)}] $H$ is bipartite.
\item[\textup{(iii)}] For a partite set $Z$ of $H$, if  $Z\cap S_1\neq \emptyset$, then $|Z\cap S|\le2$.\end{itemize}
\end{claim}

\begin{proof}[Proof of Claim~\ref{clm:part}]
\textup{(i)} Let $R$ be obtained from $F$ by adding $w$ and joining $w$ to every vertex of $V_o(F)\cup\{a\}$.
Since $V_o(F)\cup\{a\}\subseteq S$, $R$ is a subgraph of $G$.
As $|V_o(F)|$ is even, $V_o(R)=\{a,w\}$.
By Fact~\ref{fact:join}\textup{(i)}, $V_e(G-E(R))=\{a\}$, and $a$ is isolated since $\deg_R(a)=\deg_G(a)=3$.
Thus $\odd(R)>2$, since otherwise we could color the remaining edges with a third color.
By Theorem~\ref{thm:coloring}\textup{(ii)}, $R[V_e(R)]=F-a$ has a component of odd order.

\textup{(ii)} Let $a\in S_1$.
Since $H$ is $2$-connected, if $H$ has an odd cycle, then there is an odd cycle $C$ containing $a$ and so $C-a$ is an even order connected graph, which is a contradiction to part~\textup{(i)}.

\textup{(iii)} Let $a\in Z\cap S_1$.
Suppose that  there are distinct vertices $p,q \in Z\cap (S\setminus\{a\})$.
By Menger's theorem $H$ has a $(p,q)$-path $P$ through $a$ and both components of $P-a$ have even order. Since $V_o(P)=\{p,q\}\subseteq S$, this contradicts part~\textup{(i)}.
\end{proof}

If $|S_1|\ge3$, then both partite sets of $H$ meet $S_1$ by Claim~\ref{clm:part}\textup{(iii)}, and therefore, as $|S|\ge4$, Claim~\ref{clm:part}\textup{(iii)} implies that each partite set contains exactly two vertices of $S$.

Suppose that $\Delta(H)\le3$. Then $3\le\deg_G(u)\le4$ for every $u\ne w$.
By the parity of the degrees,
$\deg_G(u)=3$ for every $u\ne w$.  
Thus $S_1=S$, and the preceding observation also gives $\deg_G(w)=4$ and $w$ has exactly two neighbors in each partite set of $H$. It now suffices to show that $\Delta(H)\le3$.

Suppose to the contrary that $\Delta(H)\ge4$.
We first prove the following claim.
The proofs of parts~\textup{(i)}--\textup{(iii)} do not use the assumption that $\Delta(H)\ge4$.

\begin{claim}\label{clm:structure} The following hold. 
\begin{itemize}
\item[\textup{(i)}] If a cycle $C$ of $H$ meets $S_1$, then no other cycle of $H$ meets $C$ in exactly one vertex.
\item[\textup{(ii)}] When $H$ has three internally disjoint $(p,q)$-paths, $p\in S$ if and only if $q\in S$.
\item[\textup{(iii)}] Every fragment of $H$ meets $S_1$.
\item[\textup{(iv)}] There are distinct vertices $v,x$  such that $\deg_H(v)\ge4$ and $H-\{v,x\}$ has at least three components.
\end{itemize}
\end{claim}

\begin{proof}[Proof of Claim~\ref{clm:structure}]
\textup{(i)} Let $F$ be the union of two cycles of $H$ meeting in exactly one vertex.
Suppose that $a\in V(F)\cap S_1$.
Since $\deg_H(a)=2$, we have $\deg_F(a)=2$ and $a$ is not the common vertex.
Both cycles are even by Claim~\ref{clm:part}\textup{(ii)}, so $F-a$ is connected and has even order.
Since $V_o(F)=\emptyset$, this contradicts Claim~\ref{clm:part}\textup{(i)}.

\textup{(ii)} Suppose to the contrary that exactly one of $p,q$ belongs to $S$, say $p$.
Since $H-q$ is connected and $|S|$ is even, we can apply Lemma~\ref{lem:parity} with $s=p$ and $u=q$.
Choosing the $S$-join of odd order, we obtain $\odd(G)\le3$ by Fact~\ref{fact:join}\textup{(ii)}, a contradiction.

\textup{(iii)} Suppose that there is a fragment $A'$ that avoids $S_1$. Then we take a minimal fragment $A$ such that $A\subseteq A'$. Since every fragment of $H$ meets $S$, take $y\in A\cap S$.
Since $y\notin S_1$, we have $\deg_H(y)\ge4$.
As $|N_H(A)|=2$, the vertex $y$ has a neighbor $z\in A$.
By Lemma~\ref{lem:ends}\textup{(ii)}, there are three internally disjoint paths in $H$ from $y$ to each other vertex of $A\cup N_H(A)$.
Thus $A\cup N_H(A)\subseteq S$ by part~\textup{(ii)}.
As $y,z\in S\setminus S_1$, each has at least four neighbors in $S$.
Thus each partite set contains at least four vertices of $S$, contrary to Claim~\ref{clm:part}\textup{(iii)},  since $S_1\ne\emptyset$.

\textup{(iv)} Let $u\in S_1$.
By $2$-connectivity, choose a shortest cycle $C$ through $u$ containing a vertex of degree at least $4$ in $H$.
Starting at $u$, let $v$ be the first vertex of degree at least $4$ along $C$.
Let $Q_1$ and $Q_2$ be the two $(u,v)$-paths in $C$.
We may assume that $\deg_H(t)\le3$ for every $t\in V(Q_1)\setminus\{v\}$.

Let $\mathcal K$ be the set of components of $H-V(C)$ adjacent to $v$.
Since $H$ is $2$-connected and $\deg_H(u)=2$, each $K\in\mathcal K$ has a neighbor in $V(C)\setminus\{u,v\}$.
Each $K$ contains exactly one neighbor of $v$ by part~\textup{(i)}.
Since $C$ has no chord at $v$ by minimality, $|\mathcal K|=\deg_H(v)-2\ge2$.

Suppose that distinct members $K,K'\in\mathcal K$ have distinct neighbors $y,z\in V(C)\setminus\{u,v\}$, respectively.
Split the $(y,z)$-arc of $C$ containing $v$ at $v$.
Closing the resulting $(y,v)$- and $(v,z)$-paths through $K$ and $K'$, respectively, gives two cycles meeting only at $v$.
By part~\textup{(i)}, neither cycle contains $u$, so one of $y,z$ lies on $Q_1$ and the other on $Q_2$.

We show that at least two members of $\mathcal K$ have no neighbor on $Q_1-v$.
At most one member has a neighbor on $Q_1-v$, since two would share a neighbor of degree at least $4$ in $H$.
As $|\mathcal K|\ge2$, it remains to rule out the case that $|\mathcal K|=2$ and some $K\in\mathcal K$ has a neighbor $t$ on $Q_1-v$.
In this case, $\deg_H(v)=4$ and $\deg_H(t)=3$, so $v\in S$ and $t\notin S$.
The two $(v,t)$-arcs of $C$ and a $(v,t)$-path through $K$ are internally disjoint, contrary to part~\textup{(ii)}.

Choose distinct $K_1,K_2\in\mathcal K$ with no neighbor on $Q_1-v$.
All their neighbors on $C-v$ lie on $Q_2$ and hence coincide at a single vertex $x$.
Thus $N_H(V(K_1))=N_H(V(K_2))=\{v,x\}$.
Hence $K_1$ and $K_2$ are components of $H-\{v,x\}$ and $u$ lies in a third component.
\end{proof}

Let $v,x$ be as in Claim~\ref{clm:structure}\textup{(iv)} and let $H_1,\ldots,H_r$ be the components of $H-\{v,x\}$, where $r\ge3$.
By Claim~\ref{clm:structure}\textup{(iii)}, each fragment $V(H_i)$ contains a vertex $b_i\in S_1$.
By $2$-connectivity, choose a $(v,x)$-path $R_i$ through $b_i$ with all internal vertices in $H_i$.
If some component, say $H_1$, contains two neighbors of $v$, then joining them in $H_1$ gives a cycle through $v$ meeting $R_2\cup R_3$ only at $v$, contrary to Claim~\ref{clm:structure}\textup{(i)}.
Thus each $H_i$ contains exactly one neighbor of $v$, so $r=|N_H(v)\setminus\{x\}|$.

Since $|S_1|\ge r\ge3$, we have $|S|=4$.
As $b_1,b_2,b_3\in S\setminus\{v,x\}$, at most one of $v,x$ belongs to $S$.
By Claim~\ref{clm:structure}\textup{(ii)} applied to $R_1,R_2,R_3$, neither belongs to $S$.
Since $S=V_e(H)$, $\deg_H(v)$ is odd and
 $4\le\deg_H(v)-1\le r\le |S_1|\le |S|=4$.
Thus $r=4$ and $S=\{b_1,b_2,b_3,b_4\}$.
The four subpaths $vR_i b_i$ meet pairwise only at $v$, so their union is a connected $S$-join.
Exactly two have odd length, since each partite set contains two vertices of $S$.
Hence their union has odd order.
By Fact~\ref{fact:join}\textup{(ii)}, we obtain $\odd(G)\le3$, a contradiction. Therefore $\Delta(H)\le3$, as desired.\end{proof}

\section{The $2$-connected case}\label{sec:two}

\subsection{Proof of Theorem~\ref{thm:yokoi}}\label{subsec:construction}

\begin{figure}[!htb]
\centering
\begin{tikzpicture}[scale=1.2,line cap=round,line join=round,
    link/.style={line width=.35pt},
    clique/.style={line width=.5pt}]
\def\rad{2.10}
\def\vertexradius{1.75pt}
\pgfmathsetmacro{\half}{\rad*sin(36)}
\pgfmathsetmacro{\offset}{\rad*cos(36)}
\foreach \i in {1,...,5}{
 \pgfmathsetmacro{\thetaA}{90+(\i-.5)*72}
    \begin{scope}[shift={(\thetaA:\offset)},rotate=\thetaA+90]
    \coordinate (p) at (-.43, .44);
    \coordinate (q) at ( .43, .44);
    \coordinate (s) at ( .43,-.44);
    \coordinate (t) at (-.43,-.44);
    \foreach \k in {p,q,s,t}{
        \draw[link] (-\half,0)--(\k)--(\half,0);
    }
    \draw[clique] (p)--(q)--(s)--(t)--cycle (p)--(s) (q)--(t);
    \foreach \k in {p,q,s,t}{\fill[black] (\k) circle (\vertexradius);}
    \end{scope}
}
\foreach \i in {1,...,5}{
    \pgfmathsetmacro{\ang}{90+(\i-1)*72}
    \fill[black] (\ang:\rad) circle (\vertexradius);
    \node[font=\normalsize,inner sep=0pt] at (\ang:\rad+.37) {$v_{\i}$};
}
\end{tikzpicture}

\vspace{0.1cm}

\caption{The graph $Q(C_5,2)$. The vertices $v_i$ have degree $8$ and all others have degree $5$.}
\label{fig:examples}
\end{figure}
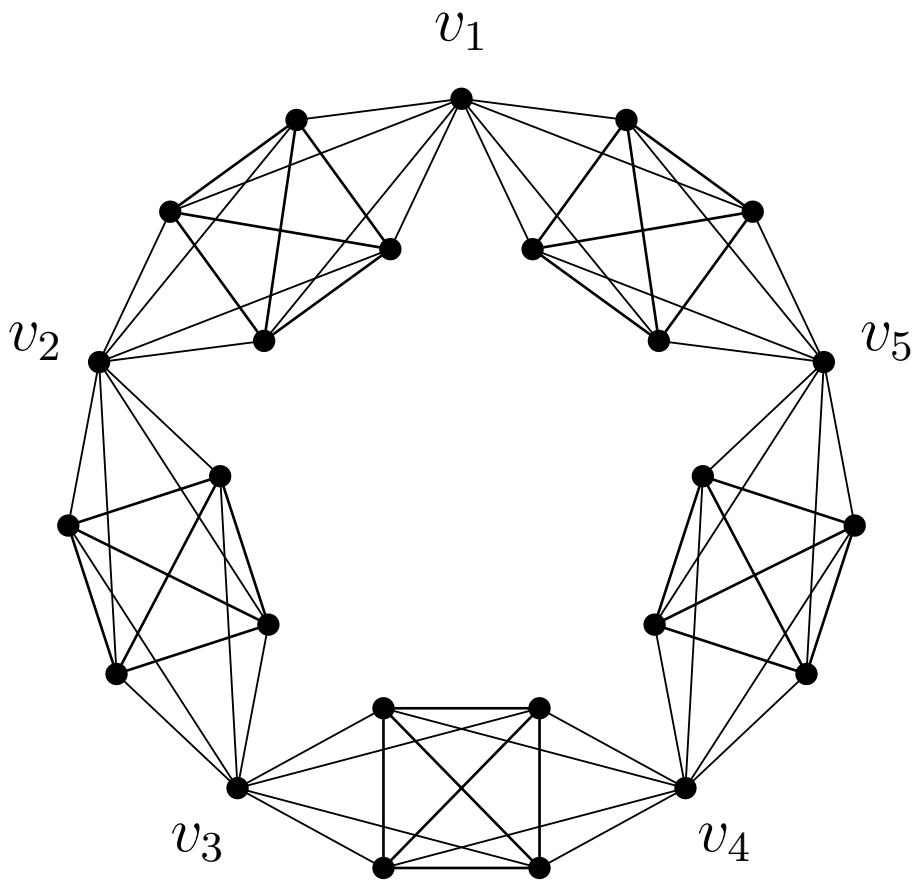

Recall that in $Q(M,m)$ each edge $e=xy$ of $M$ is replaced by a clique on $2m$ new vertices, all adjacent to both $x$ and $y$.
See Figure~\ref{fig:examples} for an illustration.

A loopless multigraph is $2$-connected if its underlying simple graph is $2$-connected.

\pagebreak[3]
\begin{proposition}\label{prop:examples}
Let $M$ be a $2$-connected loopless multigraph of odd order and let $m$ be a positive integer. Then $Q(M,m)$ is $2$-connected and has odd chromatic index $4$, minimum degree $2m+1$, and edge connectivity $2m+1$.
\end{proposition}

\begin{proof}
Let $G=Q(M,m)$.
For each $e\in E(M)$, let $A_e$ be the vertex set of the clique replacing $e$. Note that $|A_e|=2m$, 
each vertex of $A_e$ has degree $2m+1$, and each $v\in V(M)$ has even degree  $\deg_G(v)=\sum_{e\ni v}|A_e|\ge 4m$.
Thus $V_e(G)=V(M)$ and $\delta(G)=\delta_o(G)=2m+1$.
Deleting a vertex of a clique leaves each clique nonempty, so for every $e=xy\in E(M)$ there is still a path $xuy$ with $u\in A_e$.
For $v\in V(M)$, the graph $M-v$ is connected and each clique retains a neighbor in $V(M)\setminus\{v\}$.
Thus $G$ is $2$-connected.

\pagebreak[3]
\begin{claim}\label{clm:odd-index}
$\odd(G)=4$.
\end{claim}

\begin{proof}[Proof of Claim~\ref{clm:odd-index}]
Suppose that $G$ has an odd edge coloring with at most three colors.
Using this coloring, we will construct an odd factor of $M$, contradicting the handshaking lemma since $M$ has odd order.

Exactly two colors occur at each $v\in V(M)$ since $\deg_G(v)$ is positive and even.
For each $e$ incident with $v$, the counts of these colors on the edges from $v$ to $A_e$ sum to $|A_e|$.
Let $p_e(v)\in\{0,1\}$ denote the common parity of the two counts.

We show that $p_e(x)=p_e(y)$ for every $e=xy\in E(M)$.
Fix $e=xy$.
Each vertex of $A_e$ has odd degree and hence sees one or three colors.
If some $u\in A_e$ sees only one color, then every other vertex of $A_e\cup\{x,y\}$ sees that color on its edge to $u$.
Otherwise, every vertex of $A_e$ sees all three colors, and $x$ and $y$ share a color since each sees two.
In either case, some color $c$ occurs at every vertex of $A_e\cup\{x,y\}$.
Counting incidences of color $c$ in $A_e$ gives $p_e(x)+p_e(y)\equiv |A_e|\equiv0\pmod 2$ since each edge of color $c$ in $G[A_e]$ is counted twice. Thus $p_e(x)=p_e(y)$.

Let $J=\{e=xy\in E(M)\mid p_e(x)=p_e(y)=1\}$. For $v\in V(M)$, summing the counts of either color at $v$ modulo $2$ gives
\[
 \deg_J(v)=\sum_{e\ni v}p_e(v)\equiv1\pmod 2.
\]
Thus $J$ is an odd factor of $M$, a contradiction.
By Theorem~\ref{thm:pyber}, we conclude that $\odd(G)=4$.
\end{proof}

By Claim~\ref{clm:odd-index}, it remains to show that $G$ has edge connectivity ${2m+1}$.
Let $L$ be a minimum edge cut of $G$.
Let $X$ and $Y$ be the vertex sets of the two components
of $G-L$, where $X\cap V(M)\ne\emptyset$.

Suppose that $V(M)\cap Y\neq \emptyset$. 
Since $M$ has no bridge, at least two edges of $M$
join $X$ and $Y$.
For each such $e=xy$ and each $u\in A_e$, exactly one of $xu,yu$ lies in $L$, so $|L|\ge 2m+2m={4m}$.
Otherwise, choose $e$ with $k=|Y\cap A_e|\ge1$.
Counting edges from $Y\cap A_e$ to $X$ gives
\[
 |L|\ge k(|A_e|+2-k)=|A_e|+1+(k-1)(|A_e|+1-k)\ge {2m+1}.
\]
Hence ${2m+1}\le |L|\le\delta(G)={2m+1}$.
\end{proof}

The same proof applies when the cliques replacing the edges of $M$ have arbitrary positive even orders, with $2m$ in the conclusion replaced by the smallest of these orders.

\begin{proof}[Proof of Theorem~\ref{thm:yokoi}]
By Proposition~\ref{prop:examples}, $Q(C_3,m)$ is $2$-connected and has odd chromatic index $4$ and edge connectivity $2m+1$ for every $m\ge1$. 
\end{proof}

\subsection{Proof of Theorem~\ref{thm:unique-even}}\label{subsec:unique-even}

\begin{proof}[Proof of Theorem~\ref{thm:unique-even}]
Let $V_e(G)=\{w\}$, $H=G-w$, and $S=N_G(w)$.
By $2$-connectivity, $\delta_o(G)\ge3$.
Suppose to the contrary that $\delta_o(G)\ge5$.
Then $w$ has no neighbor of degree $3$.
By Lemma~\ref{lem:obstruction}, choose a $2$-connected block $B$ of $H$ and a minimal fragment $A$ of $B$ such that
\[
 V(B)\cap S\ne\emptyset,\qquad
 N_H(A)=N_B(A)=\{x,y\},\qquad
 (A\cup\{x,y\})\cap S=\emptyset.\]
Since $5\le\deg_G(v)\le |A|+1$ for every $v\in A$, we have $|A|\ge4$.
Thus both $H[A\cup\{x\}]$ and $H[A\cup\{y\}]$ are $2$-connected by Lemma~\ref{lem:ends}\textup{(ii)}.
In particular, $H[A]$ is connected.

We choose $a\in N_H(x)\cap A$ so that $H[A]-a$ is connected.
If $H[A]$ has no cut vertex, then choose any vertex $a$ of $N_H(x)\cap A$.
Otherwise, let $A_0$ be the interior of an end block of $H[A]$.
Applying the observation preceding Lemma~\ref{lem:blocks} to the $2$-connected graph $H[A\cup\{x\}]$ with $w=x$, we obtain $N_H(x)\cap A_0\ne\emptyset$.
Thus we may choose $a\in N_H(x)\cap A_0$ since no vertex of $A_0$ is a cut vertex of $H[A]$.
 
We will find a spanning subgraph $L$ of $H-xa$ such that
the following conditions hold for some $u\in A\setminus\{a\}$.
\begin{enumerate}
\item[\textup{(i)}] $L$ contains three internally disjoint $(a,u)$-paths.
\item[\textup{(ii)}] $L-u$ is connected.
\item[\textup{(iii)}] Every $(x,a)$-path in $L$ meets $S$.
\end{enumerate}

Since $A$ is a fragment of the $2$-connected block $B$ and $N_H(A)=N_B(A)$, the graph $H-A$ is connected.
As $V(B)\cap S\neq \emptyset$, 
choose $b\in V(B)\cap S$.
By the $2$-connectivity of $B$, choose an $(x,y)$-path $Q$ in $B$ through $b$.
Since $N_H(A)=\{x,y\}$ and $(A\cup\{x,y\})\cap S=\emptyset$, $Q$ avoids $A$.
Let $T$ be a spanning tree of $H-A$ containing $Q$ and let
\[
 L=T\cup H[A\cup\{y\}].
\]

Let $u\in A$ be arbitrary.
Since $H[A\cup\{y\}]$ is $2$-connected, $H[A\cup\{y\}]-u$ is connected.
As $y\in V(T)$, it follows that $L-u$ is connected, proving~\textup{(ii)} for every $u\in A$.
Moreover, $V(T)\cap(A\cup\{y\})=\{y\}$ and $Q$ is the unique $(x,y)$-path in $T$.
Thus every $(x,a)$-path in $L$ contains $Q$ and hence passes through $b\in S$, proving~\textup{(iii)}.

It remains to choose $u\in A\setminus\{a\}$ satisfying~\textup{(i)}.
Since $H[A]-a$ is connected and $\deg_{H[A]}(a)\ge\deg_G(a)-2\ge3$, we can choose a cycle $C$ of $H[A]$ through $a$ and an edge $at\in E(H[A])\setminus E(C)$.
Again by the connectivity of $H[A]-a$, choose a shortest path $R$ in $H[A]$ starting with $at$ and ending at a vertex $u\in V(C)\setminus\{a\}$.
Then $R$ meets $C$ only at its ends, so $R$ and the two $(a,u)$-arcs of $C$ give three internally disjoint $(a,u)$-paths in $H[A]\subseteq L$.

Let $S'=S\cup\{x,a\}$.
Since $|S'|=|S|+2$ is even, $a\in S'$, and $u\notin S'$, conditions~\textup{(i)} and~\textup{(ii)} allow us to apply Lemma~\ref{lem:parity} to $L$ with $s=a$.
Thus $L$ has an $S'$-join $F$ of odd order whose components all meet $S'$.

We show that every component of $F$ meets $S$.
Suppose to the contrary that some component $D$ of $F$ avoids $S$.
Since $D$ meets $S'$ and $\bd F=S'$, we have
\[
 \emptyset\ne V_o(D)=V(D)\cap S'\subseteq\{x,a\}.
\]
By the handshaking lemma, $V_o(D)=\{x,a\}$.
Thus $D$ contains an $(x,a)$-path avoiding $S$, contrary to condition~\textup{(iii)}.

Since $xa\notin E(L)$ and $x,a\in V(F)$, we have
\[
 \bd(F\cup\{xa\})=S'\sd\{x,a\}=S
 \qquad\text{and}\qquad V(F\cup\{xa\})=V(F).
\]
Thus $F\cup\{xa\}$ is an $S$-join of odd order in $H$ whose components all meet $S$.
By Fact~\ref{fact:join}\textup{(ii)}, we obtain $\odd(G)\le3$, a contradiction.
Therefore $\delta_o(G)=3$.\end{proof}

\subsection{Proof of Theorem~\ref{thm:minimum}}\label{subsec:minimum}

\begin{proof}[Proof of Theorem~\ref{thm:minimum}]
Let $G$ be a $2$-connected graph of minimum order $n$
subject to $\delta(G)\ge k$ and $\odd(G)=4$.
By Proposition~\ref{prop:examples}, $Q(C_3,(s-1)/2)$ is $2$-connected and has minimum degree $s\ge k$ and odd chromatic index $4$.
Each edge of $C_3$ is replaced by a clique on $s-1$ new vertices joined to both ends of the edge, so $n\le 3+3(s-1)=3s$.

Let $r=|V_e(G)|$.
By Theorem~\ref{thm:pyber} and the handshaking lemma, both $n$ and $r$ are odd.
If $r=1$, then Theorem~\ref{thm:unique-even} gives $\delta_o(G)=3$, contrary to $\delta(G)\ge k\ge4$.
Hence $r\ge3$.

For each $w\in V_e(G)$, let ${\mathcal A}_w$ be the family of interiors of the end blocks of $G-w$.
By Lemma~\ref{lem:blocks}, ${\mathcal A}_w$ has at least two members, all contained in $V_o(G)$.
For $A\in{\mathcal A}_w$, we have $N_G(A)=\{w,z\}$, where $z$ is the cut vertex of $G-w$ in the corresponding block.
Each vertex of $A$ has odd degree at least $k$ in $G$.
Thus $s\le\deg_G(v)\le |A|+1$ for every $v\in A$, and hence $|A|\ge s-1$.

For each $v\in V_o(G)$, let
\[
 W(v)=\{w\in V_e(G)\mid v\in A\text{ for some }A\in\mathcal A_w\}.
\]
We show that $|W(v)|\le2$ for every $v\in V_o(G)$.
Fix $v\in V_o(G)$.
Since $G$ is $2$-connected and $r\ge3$, by Menger's theorem,
there are two paths from $v$ to distinct vertices $w_1,w_2\in V_e(G)$ that meet only at $v$ and have all their internal vertices in $V_o(G)$.
For $w\in W(v)$, let $A$ be the member of $\mathcal A_w$ containing $v$.
Since $A\subseteq V_o(G)$, both paths leave $A$, and they do so through distinct vertices of $N_G(A)$.
As $|N_G(A)|=2$ and $w\in N_G(A)$, one of the paths contains $w$ and hence ends at $w$.
Thus $W(v)\subseteq\{w_1,w_2\}$.

Since the members of each $\mathcal A_w$ are pairwise disjoint, each $v\in V_o(G)$ is counted exactly $|W(v)|$ times in the following double sum.
As $|\mathcal A_w|\ge2$ for every $w\in V_e(G)$, we have
\begin{equation}\label{eq:count}
 2r(s-1)
 \le \sum_{w\in V_e(G)}\sum_{A\in\mathcal A_w}|A|
 = \sum_{v\in V_o(G)}|W(v)|
 \le 2(n-r).
\end{equation}
It follows that
\[
 3s\le rs\le n\le3s.
\]
Thus $r=3$ and $n=3s$.
Equality holds throughout~\eqref{eq:count}, so each $\mathcal A_w$ consists of two sets of size $s-1$ and $|W(v)|=2$ for every $v\in V_o(G)$.

For every $w\in V_e(G)$, $A\in\mathcal A_w$, and $v\in A$, we have $s\le\deg_G(v)\le |A|+1=s$.
Thus $G[A]$ is a clique and every vertex of $A$ is adjacent to both vertices of $N_G(A)$.
In particular, every $v\in V_o(G)$ is adjacent to both vertices of $W(v)$.
For every such $A$ and every $v\in A$, we have $W(v)\subseteq N_G(A)$ and hence $W(v)=N_G(A)$ since both sets have size two.
Thus $G[A]$ is a component of $G[V_o(G)]$.
Since these components cover $V_o(G)$ and $|V_o(G)|=3(s-1)$, the graph $G[V_o(G)]$ consists of three disjoint cliques of order $s-1$.

For each $z\in V_e(G)$, the two members of $\mathcal A_z$ are the vertex sets of two of these cliques.
For every vertex $v$ of the remaining clique, we have $z\notin W(v)$ and hence $W(v)=V_e(G)\setminus\{z\}$.
Thus each pair of vertices of $V_e(G)$ is the neighborhood of exactly one of the three cliques.

We show that $V_e(G)$ is independent.
Suppose to the contrary that $xy\in E(G)$, where $V_e(G)=\{x,y,z\}$.
Let $A$ be the vertex set of the clique with $N_G(A)=\{x,y\}$.
Let $X=A\cup\{y\}$ and $Y=V(G-x)\setminus X$.
Every vertex of $A$ is adjacent to both $x$ and $y$, and every vertex of the other two cliques is adjacent to $z$.
Thus $(X,Y)$ is a connected bipartition of $G-x$.
Since $xy\in E(G)$, we have
\[
 |X\cap V_e(G)|=1
 \qquad\text{and}\qquad
 |X\cap N_G(x)|=|A|+1=s.
\]
Both numbers are odd.
By Lemma~\ref{lem:split} with $w=x$, we obtain $\odd(G)\le3$, a contradiction.
Therefore $V_e(G)$ is independent, and hence $G\cong Q(C_3,(s-1)/2)$.\end{proof}

\section*{Acknowledgments}
{\clubpenalty=10000\widowpenalty=10000
This work was supported by the National Research Foundation of Korea (NRF) grant funded by the Korea government (MSIT) (\mbox{No.~RS-2025-00523206}) and by the New Faculty Startup Fund from Seoul National University.\par}

\section*{Declaration of generative AI use}

ChatGPT was used to assist in preparing an initial draft. 
The author subsequently  rewrote the manuscript and takes full responsibility for its final content.

\end{document}